\documentclass[11pt,a4paper]{article}
\usepackage[a4paper,top=0.82in,bottom=1.05in,textwidth=6in]{geometry}
\usepackage{amsmath,amssymb,amsthm}
\usepackage{xcolor}
\usepackage{xurl}
\usepackage[hidelinks]{hyperref}
\newtheorem{theorem}{Theorem}[section]
\newtheorem{proposition}[theorem]{Proposition}
\newtheorem{lemma}[theorem]{Lemma}
\theoremstyle{definition}
\newtheorem{definition}[theorem]{Definition}
\newcommand{\F}{\mathcal F}
\newcommand{\A}{\mathcal A}
\newcommand{\B}{\mathcal B}
\newcommand{\G}{\mathcal G}
\newcommand{\Hh}{\mathcal H}
\newcommand{\K}{\mathcal K}
\newcommand{\T}{\mathcal T}
\newcommand{\St}{\mathcal S}
\newcommand{\cum}{\operatorname{cum}}

\title{Stability and exact bounds in sum-intersection\\ Erd\H{o}s--Ko--Rado problems}
\author{Gyula O.H. Katona\textsuperscript{a}, Yakov Shubin\textsuperscript{b}, Zixuan Yang\textsuperscript{c\,*}\\[5pt]
\small \textsuperscript{a}Alfr\'ed R\'enyi Institute of Mathematics,\\[-1pt]
\small Hungarian Academy of Sciences, Budapest, Hungary\\[-1pt]
\small \textsuperscript{b}Moscow Institute of Physics and Technology, Moscow, Russia\\[-1pt]
\small \textsuperscript{c}School of Mathematics, Northwest University, Xi'an, Shaanxi, P.R. China}
\date{}
\begin{document}
\maketitle
\begingroup
\renewcommand{\thefootnote}{\fnsymbol{footnote}}
\footnotetext[1]{Corresponding author.\\
E-mail addresses: \texttt{katona.gyula.oh@renyi.hu} (G. Katona), \texttt{shubin.yakoff@gmail.com} (Y. Shubin), \texttt{yangzixuan@nwpu.edu.cn} (Z. Yang)}
\endgroup
\begin{abstract}
A family of $k$-subsets satisfies the sum-intersection condition if the sum of pairwise intersections over any $\ell$ distinct members is at least $q$, extending the classical Erd\H{o}s--Ko--Rado  pairwise intersection condition.

In this paper, we first establish a structural characterization for inclusion-maximal families satisfying the condition: for sufficiently large $n$, every such family can be represented as a union of a bounded number of stars with possibly different center sizes, whose centers form an antichain. According to this characterization, we derive the leading asymptotic order of the maximum family size, exact extremal bounds for multiple parameter ranges, and stability estimates for near-extremal families, resolving the first open threshold proposed by Katona and Wang (2026).

Moreover, we identify an infinite family of parameters where the unique extremal family (up to isomorphism) consists of one full $1$-star and three $2$-stars whose centers form a triangle. This construction breaks the prior paradigm that extremal families are exclusively unions of stars with pairwise disjoint centers.

\end{abstract}

\section{Introduction}
For a positive integer $n$, denote $[n]=\{1,2,\ldots,n\}$. Given a set $X$ and an integer $k\ge0$, denote by $2^X$ and $\binom{X}{k}$ the collection of all subsets and all $k$-element subsets ($k$-sets) of $X$, respectively. A \emph{family} is simply a collection of sets. A \emph{$t$-star} is the family of all $k$-element subsets of $[n]$ containing a fixed $t$-element set.

Let $\F\subseteq\binom{[n]}{k}$ be a family of $k$-element subsets. Choose an integer $\ell\ge2$ and define the \emph{cumulative intersection} (term suggested by P\'eter Frankl) as follows. Let
\[
\cum_\ell(\F)=\min\sum_{1\le i<j\le\ell}|F_i\cap F_j|,
\]
where the minimum is taken over all choices of $\ell$ distinct members of $\F$.

Let $E(n,k,\ell,q)$ denote the class of families $\F\subseteq\binom{[n]}{k}$ satisfying $\cum_\ell(\F)\ge q$. We introduce the notation $e(n,k,\ell,q)=\max|\F|$, where the maximum is taken over all $\F\in E(n,k,\ell,q)$. The problem of determining $e(n,k,\ell,q)$ generalizes several classical problems in extremal set theory. We begin by stating the celebrated Erd\H{o}s--Ko--Rado theorem in terms of $e(n,k,\ell,q)$.

\begin{theorem}[Erd\H{o}s, Ko, and Rado, \cite{EKR}]\label{thm:EKR}
If $k\ge1$ and $2k\le n$, then
\[
e(n,k,2,1)=\binom{n-1}{k-1}.
\]
\end{theorem}

Erd\H{o}s, Ko, and Rado \cite{EKR} also considered the case $\ell=2$ for general $q$ and obtained the following result for sufficiently large $n$.
\begin{theorem}[Erd\H{o}s, Ko, and Rado, \cite{EKR}]\label{thm:tEKR}
Let $k$ and $q$ be fixed integers with $1\le q\le k$. For sufficiently large $n$,
\[
e(n,k,2,q)=\binom{n-q}{k-q}.
\]
\end{theorem}
An extremal example in Theorem~\ref{thm:tEKR} is a $q$-star. The value of $e(n,k,2,q)$ for all $1\le q\le k\le n$ was determined by Ahlswede and Khachatrian \cite{AK}.

One can see that the condition $\cum_2(\F)\ge1$ implies that $\cum_\ell(\F)\ge\binom{\ell}{2}$. Recently, Frankl, Katona, and Nagy \cite{FKN} showed that an even weaker condition yields the same bound as in the Erd\H{o}s--Ko--Rado theorem for sufficiently large $n$. Nagy \cite{Nagy} proved the case $\ell=3$ earlier.
\begin{theorem}[Frankl, Katona, and Nagy, \cite{FKN}]\label{thm:FKN1}
For fixed $k,\ell\ge2$ and sufficiently large $n$,
\[
e\left(n,k,\ell,\binom{\ell-1}{2}+1\right)=\binom{n-1}{k-1}.
\]
\end{theorem}
For $q=1$, the condition $\cum_\ell(\F)\ge1$ is equivalent to $\F$ containing no $\ell$ pairwise disjoint sets. Thus, determining $e(n,k,\ell,1)$ corresponds to the Erd\H{o}s Matching Conjecture (abbreviated as EMC) \cite{EMC}. Consequently, varying $q$ from $1$ to $\binom{\ell-1}{2}+1$ in the problem of determining $e(n,k,\ell,q)$ interpolates between EMC and the regime in which a $1$-star is extremal. A major recent advance towards EMC was obtained by Cao, Liu, and Zhang \cite{CLZ}. Subsequently, Chi, Sun, and Wang \cite{CSW} proved the conjecture for every fixed  $k\ge3$ and all sufficiently large $\ell$.

We now introduce several known results on cumulative intersection. The following result generalizes Theorem~\ref{thm:FKN1}.
\begin{theorem}[Frankl, Katona, and Nagy, \cite{FKN}]\label{thm:FKNt}
Let $k,\ell,t'$ be integers with $1\le t'<k$ and $\ell\ge3$. For sufficiently large $n$,
\[
e\left(n,k,\ell,\binom{\ell}{2}(t'-1)+\binom{\ell-1}{2}+1\right)=\binom{n-t'}{k-t'}.
\]
\end{theorem}
The bound in Theorem~\ref{thm:FKNt} is attained by a $t'$-star. The next two results obtained by Katona and Wang \cite{KW} concern unions of two stars.
\begin{theorem}[Katona and Wang, \cite{KW}]\label{thm:KW1}
Let $s\ge0$, $k\ge1$, and $\ell\ge2$ be integers such that $2s+1\le\ell$ and $k\ge\ell-s-1$. For sufficiently large $n$,
\[
e\left(n,k,\ell,\binom{\ell-1}{2}-s\right)=\binom{n-1}{k-1}+\binom{n-\ell+s+1}{k-\ell+s+2}.
\]
\end{theorem}
\begin{theorem}[Katona and Wang, \cite{KW}]\label{thm:KWt}
Let $k,\ell,t'$ be integers with $t'\ge1$, $\ell\ge3$, and $k\ge t'+\ell-2$. For sufficiently large $n$,
\[
e\left(n,k,\ell,\binom{\ell}{2}(t'-1)+\binom{\ell-1}{2}\right)=\binom{n-t'}{k-t'}+\binom{n-t'-\ell+2}{k-t'-\ell+3}.
\]
\end{theorem}
The bounds in Theorems~\ref{thm:KW1} and~\ref{thm:KWt} are attained by the union of a $1$-star and an $(\ell-s-2)$-star with disjoint centers, and by the union of a $t'$-star and a $(t'+\ell-3)$-star whose centers intersect in $t'-1$ elements, respectively.

Our approach to determining $e(n,k,\ell,q)$ begins with a structural result for all inclusion-maximal admissible families, rather than an a priori choice of extremal constructions. Theorem~\ref{thm:structure} reduces the study of inclusion-maximal
admissible families to the analysis of a bounded collection of minimal
centers. We use this reduction to determine the leading term of
$e(n,k,\ell,q)$, establish stability, and obtain exact bounds.

To state the asymptotic result, we first define the following function.
If $\ell,r$ are positive integers, divide $\ell$ by $r$: $\ell=ar+b$ ($0\le b<r$), and define
\[
t(\ell,r)=b\binom{a+1}{2}+(r-b)\binom a2.
\]
We also set $t(0,r)=0$.
The following result determines both the order of growth and the leading coefficient of $e(n,k,\ell,q)$ throughout the range $1\le q\le(k-1)\binom{\ell}{2}$.

\begin{theorem}\label{thm:asym}
Let $k,\ell,d,r,q$ be fixed integers with $k,\ell\ge2$, $1\le d<k$, and $1\le r\le\ell-1$. If
\[
(d-1)\binom{\ell}{2}+t(\ell,r+1)<q\le(d-1)\binom{\ell}{2}+t(\ell,r),
\]
then, as $n\to\infty$,
\[
e(n,k,\ell,q)=r\binom{n-d}{k-d}+O(n^{k-d-1}).
\]
\end{theorem}
As $r$ increases from $1$ to $\ell$, the value of $t(\ell,r)$ decreases strictly from $\binom{\ell}{2}$ to $0$. Consequently, every integer $q$ with $1\le q\le(k-1)\binom{\ell}{2}$ satisfies the inequalities in Theorem~\ref{thm:asym} for a unique pair $(d,r)$.

Under the conditions of Theorem~\ref{thm:asym}, for sufficiently large $n$, every inclusion-maximal admissible family has no minimal center of size less than $d$ and at most $r$ minimal centers of size $d$, and every extremal family has exactly $r$ minimal centers of size $d$. Moreover, we prove a stability result in Section~\ref{sec:structure}. Thus the minimal centers of smallest size determine the leading term, while larger centers contribute only to the error term.

To determine the exact value, we need further restrictions on the minimal centers. In Theorem~\ref{thm:multistar}, we show that, for $k,\ell\ge2$, $1\le r\le\ell-1$ and $t(\ell-1,r)<q\le t(\ell,r)$, the union of $r$ $1$-stars is the unique extremal family up to isomorphism for sufficiently large $n$. The next theorem identifies a range in which the union of $r$ $1$-stars and one additional star with pairwise disjoint centers is extremal.

\begin{theorem}\label{thm:extra}
Fix integers $r\ge1$, $d\ge2$, $\ell\ge rd+2$ and $k>d$. Let $a=\lceil\ell/(rd+1)\rceil$. Let $q$ be an integer such that
\[
t(\ell-a,r)+d\binom a2-a+2\le q\le t(\ell-a,r)+d\binom a2.
\]
For all sufficiently large $n$,
\[
e(n,k,\ell,q)=\binom nk-\binom{n-r}{k}+\binom{n-r-d}{k-d}.
\]
\end{theorem}
The bound in Theorem~\ref{thm:extra} is attained by the union of $r$ $1$-stars and one $d$-star with pairwise disjoint centers.

Note that Theorem~\ref{thm:KW1} does not cover the range $\ell\le2s$, and the first value of $s$ in this range is $\lceil\ell/2\rceil$, corresponding to the threshold
$
T_\ell:=\binom{\ell-1}{2}-\left\lceil\ell/2\right\rceil.
$
The following theorem determines $e(n,k,\ell,T_\ell)$, resolving the first threshold beyond the range of Theorem~\ref{thm:KW1}.
 The remark at the end of Section~\ref{sec:threshold} covers the remaining values of $k$.
\begin{theorem}\label{thm:threshold}
Let $k\ge1$ and $\ell\ge2$ be fixed integers with $k\ge\lfloor\ell/2\rfloor-1$. For sufficiently large $n$, the following hold.
\begin{enumerate}
\renewcommand{\labelenumi}{(\roman{enumi})}
\item If $\ell\in\{2,3\}$, then
$
e(n,k,\ell,T_\ell)=\binom nk.
$
\item If $\ell=2m\ge4$, then
\[
e(n,k,2m,T_{2m})=\binom{n-1}{k-1}+\binom{n-m+1}{k-m+2}-\binom{n-m-1}{k-m+2}.
\]
\item If $\ell=2m+1\ge5$, then
\[
e(n,k,2m+1,T_{2m+1})=\begin{cases}
4, &\text{for }m=2\text{ and }k=1,\\[3pt]
\displaystyle\binom{n-1}{k-1}+2, &\text{for}~m\ge3\text{ and }k=m-1,\\[7pt]
\displaystyle\binom{n-1}{k-1}+\binom{n-m}{k-m+1},&\text{for }~k\ge m.
\end{cases}
\]
\end{enumerate}
\end{theorem}

Our final result, Theorem~\ref{thm:triangle}, exhibits a triangular
extremal configuration that highlights the role of higher-order
intersections among minimal centers. It shows that center sizes and
pairwise intersection sizes alone need not determine the exact
extremal structure

The rest of the paper is organized as follows. 
In Section~\ref{sec:structure},  we begin with a rough structural description of extremal families, and then use this structural result to prove  Theorem~\ref{thm:asym}, the stability result and the reduction lemmas for the exact problem. We prove Theorems~\ref{thm:extra} and~\ref{thm:threshold} in Sections~\ref{sec:extra} and~\ref{sec:threshold}, respectively. In Section~\ref{sec:triangle}, we proves Theorem~\ref{thm:triangle} and establishes uniqueness of the triangular construction.

\section{Preliminaries}
For integers $a,b$, let $[a,b]=\{a,a+1,\ldots,b\}$ if $a\le b$, and $[a,b]=\emptyset$ otherwise.
For a family $\A$ and a set $S$, we write $\A[S]=\{A\in\A:S \subseteq A\}$ and $\A(S)=\{A\setminus S:A\in\A,\ S\subseteq A\}$. For $C\subseteq[n]$ with $|C|\le k$, we denote a star
\[
\St(C)=\left\{F\in\binom{[n]}k:C\subseteq F\right\}
\]
with center $C$. Throughout, we use the terms $1$-star and full star interchangeably. For $|T|=r$, denote the union of full stars and its size by
\[
U(T):=\left\{F\in\binom{[n]}k:F\cap T\ne\emptyset\right\},\qquad U_r(n,k):=\binom nk-\binom{n-r}k.
\]
Throughout, $k$ and $\ell$ are fixed, and all asymptotic estimates are taken as $n\to\infty$. For distinct sets $F_1,\ldots,F_j$, write $\cum(F_1,\ldots,F_j)=\sum_{1\le u<v\le j}|F_u\cap F_v|$. In particular, $\cum(F_1)=0$.

\begin{proposition}\label{prop:balance}
For integers $s\ge0$ and $r\ge1$,
\[
\min_{\substack{a_1+\cdots+a_r=s\\ a_i\in\mathbb Z_{\ge0}}}\sum_{i=1}^r\binom{a_i}{2}=t(s,r).
\]
If $s\ge r$, the same minimum is obtained by requiring all $a_i$ to be positive.
\end{proposition}
\begin{proof}
If $a_i\ge a_j+2$, replacing $(a_i,a_j)$ by $(a_i-1,a_j+1)$ changes the sum by $a_j-a_i+1<0$. Hence every minimizing vector has all coordinates differing by at most one. Writing $s=ur+b$, where $0\le b<r$, exactly $b$ coordinates equal $u+1$ and the remaining $r-b$ equal $u$. This gives $t(s,r)$; if $s\ge r$, all these coordinates are positive.
\end{proof}

\begin{definition}
A \emph{sunflower} is a family whose pairwise intersections are all equal. The common intersection is called the \emph{kernel}, and the sets obtained by deleting the kernel are called the \emph{petals}.
\end{definition}
We recall the celebrated Erd\H{o}s--Rado sunflower lemma.
\begin{lemma}[Erd\H{o}s--Rado sunflower lemma, \cite{ER}]\label{lem:sunflower}
Let $k\ge1$ and $p\ge2$ be integers. If $\A$ is a family of sets of size at most $k$ and $|\A|>k!(p-1)^k$, then $\A$ contains $p$ distinct members $A_1,\ldots,A_p$ such that $A_i\cap A_j=C$ for every $i\ne j$, for some set $C$.
\end{lemma}

The version for sets of size at most $k$ follows from the $k$-uniform version by extending each set to size $k$ with private new elements.
One of the favourite conjectures of Erd\H{o}s \cite{Erdos} is that the threshold $k!(p-1)^k$ can be replaced by $c(p)^k$. This problem has attracted considerable attention, with a breakthrough due to Alweiss, Lovett, Wu, and Zhang \cite{ALWZ} and subsequent refinements by Rao \cite{Rao} and Bell, Chueluecha, and Warnke \cite{BCW}. More recently, a proof of the full conjecture has been announced in \cite{OpenAI}.

\section{Rough structure}\label{sec:structure}
We first show that, for fixed $k$ and $\ell$ and sufficiently large $n$, every  inclusion-maximal admissible family is a union of a bounded number of stars, where the bound depends only on $k$ and $\ell$. A family $\K$ is an antichain if no member of $\K$ is contained in another. Moura \cite{Moura} studied bounded generating sets for maximal families in which every $s$ members have at least $t$ elements in common.
\begin{theorem}\label{thm:structure}
Fix integers $k\ge1$, $\ell\ge2$, $q$, and let $p=k(\ell-1)+1$. If $n\ge kp$, then every inclusion-maximal family $\F\in E(n,k,\ell,q)$ has a representation
\[
\F=\bigcup_{C\in\K}\St(C),
\]
where $\K$ consists of all inclusion-minimal sets $C\subseteq[n]$ with $|C|\le k$ such that $\St(C)\subseteq\F$. In particular, $\K$ is an antichain and $|\K|\le k!(p-1)^k$.
\end{theorem}
\begin{proof}
We first assert that if $\F$ contains a sunflower $A_1,\ldots,A_p$ with kernel $C$, then $\St(C)\subseteq\F$. Suppose otherwise, and take $B\in\St(C)\setminus\F$. By inclusion-maximality, there are distinct $F_2,\ldots,F_\ell\in\F$ such that $\cum(B,F_2,\ldots,F_\ell)<q$. The petals $A_i\setminus C$ are pairwise disjoint, and $|F_2\cup\cdots\cup F_\ell|\le k(\ell-1)<p$. Thus we can find some $A_i$ whose petal $A_i\setminus C$ is disjoint from $F_2\cup\cdots\cup F_\ell$. Since the sunflower has distinct $k$-sets and $p\ge2$, we have $|C|<k$, so $A_i\notin\{F_2,\ldots,F_\ell\}$. Then $A_i\cap F_j=C\cap F_j\subseteq B\cap F_j$ for all $2\le j\le\ell$. It follows that $\cum(A_i,F_2,\ldots,F_\ell)\le\cum(B,F_2,\ldots,F_\ell)<q$, a contradiction. Hence the assertion holds.

Let $\K$ consist of the inclusion-minimal sets $C$ with $|C|\le k$ and $\St(C)\subseteq\F$. Every $F\in\F$ itself has this property, so $\F=\bigcup_{C\in\K}\St(C)$, and $\K$ is an antichain.

We now claim that $\K$ has no sunflower with $p$ members. Suppose, for a contradiction, that $\K$ contains a sunflower $C_1,\ldots,C_p$ with kernel $D$. Since $\K$ is an antichain, $D$ is a proper subset of every $C_i$. Extend each $C_i$ to a $k$-set $A_i$ by adding fresh elements, with all added sets pairwise disjoint and disjoint from $C_1\cup\cdots\cup C_p$. This is possible since $n\ge kp$. Indeed, the total number of distinct elements required is at most
\[
\left|\bigcup_{i=1}^p C_i\right|+\sum_{i=1}^p(k-|C_i|)\le kp.
\]
Then $A_1,\ldots,A_p\in\F$ form a sunflower with kernel $D$. By the preceding argument, $\St(D)\subseteq\F$, contradicting the minimality of the $C_i$. Hence the claim holds, and by Lemma~\ref{lem:sunflower}, we have $|\K|\le k!(p-1)^k$.
\end{proof}

We now use this structural result to prove Theorem~\ref{thm:asym}.
\begin{proof}[Proof of Theorem~\ref{thm:asym}]
For the lower bound, choose disjoint sets $T,S\subseteq[n]$ with $|T|=d-1$ and $|S|=r$, and let
\[
\A=\left\{F\in\binom{[n]}k:T\subseteq F,\ F\cap S\ne\emptyset\right\}.
\]
Take any $\ell$ distinct members of $\A$ and assign each to an element of $S$ that it contains. Every pair has the $d-1$ elements of $T$ in common, and pairs assigned to the same element have at least one further common element. By Proposition~\ref{prop:balance}, their cumulative intersection is at least
\[
(d-1)\binom\ell2+t(\ell,r)\ge q.
\]
Thus $\A\in E(n,k,\ell,q)$, and
\[
|\A|=\binom{n-d+1}{k-d+1}-\binom{n-d-r+1}{k-d+1}=r\binom{n-d}{k-d}+O(n^{k-d-1}),
\]
which gives the required lower bound.

For the upper bound, let $\F$ be an extremal family. By Theorem~\ref{thm:structure}, we have
\[
\F=\bigcup_{C\in\K}\St(C),
\]
where $\K$ is the family of minimal centers and $|\K|$ is bounded in terms of $k$ and $\ell$.

We first show that every center has size at least $d$. 
Suppose, for a contradiction, that $C\in\K$ and $|C|<d$. For sufficiently large $n$, we can choose $\ell$ distinct members of $\St(C)$ whose petals are pairwise disjoint. Their cumulative intersection is
\[
|C|\binom\ell2\le(d-1)\binom\ell2<q,
\]
a contradiction.

Next, we assert that $\K$ contains at most $r$ centers with size $d$. Otherwise, suppose that $\K$ contains $r+1$ distinct centers $C_1,\ldots,C_{r+1}$ of size $d$. Choose integers $a_1,\ldots,a_{r+1}\ge0$ with sum $\ell$ whose values differ by at most one. For each $i$, choose $a_i$ members of $\St(C_i)$, with all petals pairwise disjoint and disjoint from $C_1\cup\cdots\cup C_{r+1}$. Since $d<k$, this gives $\ell$ distinct members of $\F$ for sufficiently large $n$. Two chosen members with the same center intersect in exactly $d$ elements, while two with different centers intersect in at most $d-1$ elements. Their cumulative intersection is therefore at most
\[
(d-1)\binom\ell2+\sum_{i=1}^{r+1}\binom{a_i}{2}=(d-1)\binom\ell2+t(\ell,r+1)<q,
\]
a contradiction. Hence the claim holds.

By this claim, all remaining centers have size at least $d+1$. Since the number of centers is bounded, we obtain
\[
|\F|\le\sum_{C\in\K}\binom{n-|C|}{k-|C|}\le r\binom{n-d}{k-d}+O(n^{k-d-1}).
\]
Together with the lower bound, this completes the proof of Theorem~\ref{thm:asym}.
\end{proof}

\noindent\textbf{Stability.} Under the hypotheses of Theorem~\ref{thm:asym}, let $\F\in E(n,k,\ell,q)$ and set $\delta=e(n,k,\ell,q)-|\F|$. If $\delta=o(n^{k-d})$, there is an admissible union $\Hh$ of $r$ distinct $d$-stars with $|\F\triangle\Hh|\le\delta+O(n^{k-d-1})$. Indeed, extend $\F$ to an inclusion-maximal admissible family $\G$. 
The preceding bounds on the center sizes apply to every inclusion-maximal admissible family, in particular to $\G$.
 Fewer than $r$ centers of size $d$ would give $|\G|\le(r-1)\binom{n-d}{k-d}+O(n^{k-d-1})<|\F|$ for large $n$, by Theorem~\ref{thm:asym} and $\delta=o(n^{k-d})$. The $r$ corresponding stars thus form a union $\Hh\subseteq\G$ with $|\G\setminus\Hh|=O(n^{k-d-1})$. The claim follows since $|\G\setminus\F|\le\delta$  and $|\F\triangle\Hh|\le |\G\setminus\F|+|\G\setminus\Hh|$.

The next lemma provides the first step of our reduction: from an extremal family, we can extract a union of full stars, leaving only $O(n^{k-2})$ members. The remaining family satisfies further cumulative-intersection conditions.
\begin{lemma}\label{lem:reduction}
Fix integers $k,\ell\ge2$ and $q\ge1$. For sufficiently large $n$, every inclusion-maximal family $\F\in E(n,k,\ell,q)$ contains $U(S)$ for some $S\subseteq[n]$ such that $|\F\setminus U(S)|=O(n^{k-2})$. Moreover, if $S$ is nonempty, then $q\le t(\ell,|S|)$. For every nonempty $T\subseteq S$, every $1\le j\le\ell$, and all distinct $B_1,\ldots,B_j\in\F\setminus U(T)$, we have
\[
\cum(B_1,\ldots,B_j)\ge q-t(\ell-j,|T|).
\]
\end{lemma}
\begin{proof}
Let $\K$ be the minimal centers supplied by Theorem~\ref{thm:structure}, and let $S=\{x:\{x\}\in\K\}$. Since $q>0$, we have $\emptyset\notin\K$ for sufficiently large $n$, since $\binom{[n]}k$ contains $\ell$ pairwise disjoint sets. By the choice of $S$, we have $U(S)\subseteq\F$, and every member of $\F\setminus U(S)$ contains a center of size at least two. Therefore
\[
|\F\setminus U(S)|\le k![k(\ell-1)]^k\binom{n-2}{k-2}=O(n^{k-2}).
\]

Fix a nonempty $T\subseteq S$, an integer $1\le j\le\ell$, and distinct $B_1,\ldots,B_j\in\F\setminus U(T)$. We complete these sets to $\ell$ distinct members of $\F$ by choosing $\ell-j$ additional sets from the full stars centred at the points of $T$.

Distribute these choices as evenly as possible among the $|T|$ centres. For sufficiently large $n$, we can choose all their petals pairwise disjoint and disjoint from $T\cup B_1\cup\cdots\cup B_j$. The added sets are disjoint from every $B_i$, and their cumulative intersection is $t(\ell-j,|T|)$. Hence $q\le\cum(B_1,\ldots,B_j)+t(\ell-j,|T|)$, proving the required inequality.

In particular, if $S$ is nonempty, choosing all $\ell$ sets from $U(S)$ in the same way, we can obtain $q\le t(\ell,|S|)$.
\end{proof}

We next derive the following result on unions of several $1$-stars from Lemma~\ref{lem:reduction}. The numerical bound is due to Peter Frankl (personal communication).
\begin{theorem}\label{thm:multistar}
Let $k,\ell\ge2$, $1\le r\le\ell-1$, and $t(\ell-1,r)<q\le t(\ell,r)$. For sufficiently large $n$,
\[
e(n,k,\ell,q)=U_r(n,k),
\]
and equality holds only for a union of $r$ full stars.
\end{theorem}
\begin{proof}
The lower bound follows by taking the union of $r$ full stars, whose cumulative intersection is $t(\ell,r)\ge q$  by Proposition~\ref{prop:balance} and the choice of pairwise disjoint petals avoiding the $r$ centers. 

For the upper bound, let $\F$ be an extremal family. Since $\F$ is inclusion-maximal, by Lemma~\ref{lem:reduction}, there is a set $S$ such that $U(S)\subseteq\F$ and $|\F\setminus U(S)|=O(n^{k-2})$. Let $s=|S|$.

We assert that $s=r$. 
Suppose, for a contradiction, that $s\ne r$.
We first suppose that $s<r$. Then $|\F|\le U_{r-1}(n,k)+O(n^{k-2})<U_r(n,k)$ for sufficiently large $n$, contradicting the lower bound. We now suppose that $s\ge r+1$. Note that $t(\ell,r+1)\le t(\ell-1,r)$, since a new singleton class can be added to an optimal partition of $\ell-1$. So by Lemma~\ref{lem:reduction}, we have $q\le t(\ell,s)\le t(\ell,r+1)\le t(\ell-1,r)<q$, a contradiction again. Hence $s=r$.

Finally, if there is a set $B\in\F\setminus U(S)$, then applying Lemma~\ref{lem:reduction} to this single set with $T=S$ and $j=1$, we have $0=\cum(B)\ge q-t(\ell-1,r)>0$, a contradiction. Therefore $\F=U(S)$, proving both the upper bound and the uniqueness of extremal family.
\end{proof}

The following lemma gives a recursive bound on $e(n,k,\ell,q)$.
\begin{lemma}\label{lem:recursive}
Fix integers $k\ge2$, $\ell\ge j\ge2$, $r\ge1$, and $q$. For sufficiently large $n$,
\[
e(n,k,\ell,q)\le U_r(n,k)+e(n-r,k,j,q-t(\ell-j,r)).
\]
\end{lemma}
\begin{proof}
If $q\le t(\ell-j,r)$, the right-hand side equals $\binom nk$, so the statement is obvious. Let $\F\in E(n,k,\ell,q)$ be an extremal family. We may also assume that $|\F|>U_r(n,k)$.

By Lemma~\ref{lem:reduction}, there is a set $S$ such that $U(S)\subseteq\F$ and $|\F\setminus U(S)|=O(n^{k-2})$. If $|S|<r$, then $|\F|\le U_{r-1}(n,k)+O(n^{k-2})<U_r(n,k)$ for sufficiently large $n$, a contradiction. Choose an $r$-element subset $T\subseteq S$ and let $\B=\F\setminus U(T)$.

By the same lemma, $\cum_j(\B)\ge q-t(\ell-j,r)$. Since every member of $\B$ avoids $T$, we have $|\B|\le e(n-r,k,j,q-t(\ell-j,r))$. Together with $|\F|=U_r(n,k)+|\B|$, this gives the required bound.
\end{proof}

\section{Proof of Theorem~\ref{thm:extra}}\label{sec:extra}
For $0\le j\le\ell$, let $f(j)=t(\ell-j,r)+d\binom j2$. 
Note that $t(s+1,r)-t(s,r)=\lfloor s/r\rfloor$ for every integer $s\ge0$.
For $1\le j\le\ell$, we have
\[
f(j)-f(j-1)=d(j-1)-\left\lfloor\frac{\ell-j}{r}\right\rfloor.
\]
The inequality $d(j-1)-\lfloor(\ell-j)/r\rfloor\le0$ is equivalent to $(rd+1)j\le\ell+rd$. Hence $f$ attains its minimum at $j=\left\lfloor(\ell+rd)/(rd+1)\right\rfloor=\lceil\ell/(rd+1)\rceil=a$.

We have $a\ge2$ since $\ell\ge rd+2$. The assumption on $q$ from the statement of the theorem becomes
\[
f(a)-a+2\le q\le f(a).
\]
\begin{proof}[Proof of Theorem~\ref{thm:extra}]
For the lower bound, let $S=[r]$ and $D=[r+1,r+d]$. Define $\F=U(S)\cup\St(D)$. This family has size $U_r(n,k)+\binom{n-r-d}{k-d}$. Among any $\ell$ distinct sets of $\F$, suppose that exactly $j$ avoid $S$. These $j$ members all contain $D$, while the others intersect $S$. Their cumulative intersection is therefore at least $t(\ell-j,r)+d\binom j2=f(j)\ge f(a)$. This proves the lower bound for every $q\le f(a)$.

We now show the upper bound. Applying Lemma~\ref{lem:recursive} with $j=a$, we obtain
\[
e(n,k,\ell,q)\le U_r(n,k)+e(n-r,k,a,q-t(\ell-a,r)).
\]
Since $q\ge f(a)-a+2$, we have
\[
q-t(\ell-a,r)\ge d\binom a2-a+2=(d-1)\binom a2+\binom{a-1}{2}+1.
\]
Since $e(n,k,\ell,q)$ is nonincreasing in $q$, applying Theorem~\ref{thm:FKNt} with $t'=d$ and $\ell=a$, we have $e(n-r,k,a,q-t(\ell-a,r))\le\binom{n-r-d}{k-d}$ whenever $a\ge3$. If $a=2$, the preceding inequality gives $q-t(\ell-2,r)\ge d$, and the same bound follows from Theorem~\ref{thm:tEKR}. Substituting this estimate into the bound above completes the proof.
\end{proof}

\section{Proof of Theorem~\ref{thm:threshold}}\label{sec:threshold}
\begin{proof}[Proof of Theorem~\ref{thm:threshold}]
For $\ell\in\{2,3\}$, we have $T_\ell=-1$, so every family is admissible. If $k=1$, the only remaining cases are $\ell=4,5$. Since their thresholds are positive and distinct singletons are disjoint, the respective maxima are $3$ and $4$. Hence we may assume that $k\ge2$ and $\ell\in\{2m,2m+1\}$ with $m\ge2$. Write $M_{\ell,k}(n)$ for the value stated in Theorem~\ref{thm:threshold}.

For the upper bound, by Lemma~\ref{lem:recursive}  with $r=1$ and $j=3$, we have
\[
e(n,k,\ell,T_\ell)\le\binom{n-1}{k-1}+e\left(n-1,k,3,T_\ell-\binom{\ell-3}{2}\right),
\]
where
\[
T_\ell-\binom{\ell-3}{2}=\begin{cases}3m-5,&\ell=2m,\\3m-4,&\ell=2m+1.\end{cases}
\]
If $k\ge m$, apply Theorem~\ref{thm:KWt} in the even case and Theorem~\ref{thm:FKNt} in the odd case, with $t'=m-1$. These give the required upper bounds, using Pascal's identity in the even case. The parameter requirements are $t'+3-2=m\le k$ in the even case and $t'=m-1<k$ in the odd case. The even residual bound is converted to the displayed formula by
\[
\binom{n-m}{k-m+1}+\binom{n-m-1}{k-m+1}=\binom{n-m+1}{k-m+2}-\binom{n-m-1}{k-m+2}.
\]
If $k=m-1$, three distinct $k$-sets have cumulative intersection at most $3(k-1)=3m-6$, which is less than both $3m-5$ and $3m-4$, so the residual family has at most two members. Thus
\[
e(n,k,\ell,T_\ell)\le\binom{n-1}{m-2}+2,
\]
which is again the stated bound in both cases.

For the lower bound when $\ell=2m$, take
\[
\F=U(\{1\})\cup\left\{F\in\binom{[n]}k:[2,m-1]\subseteq F,\ F\cap\{m,m+1\}\ne\emptyset\right\}.
\]
In this case we have $|\F|=\binom{n-1}{k-1}+\binom{n-m+1}{k-m+2}-\binom{n-m-1}{k-m+2}=M_{2m,k}(n)$. Consider any $2m$ distinct members, exactly $j$ of which avoid $1$. If $j\le1$, their cumulative intersection is at least $\binom{2m-1}{2}>T_{2m}$. If $j\ge2$, it is at least
\[
\binom{2m-j}{2}+(m-2)\binom j2+t(j,2)=T_{2m}+(m-1)\binom{j-2}{2}+t(j-2,2)\ge T_{2m}.
\]
Hence $\F$ is admissible.

To justify the term $t(j,2)$, assign each of the $j$ members avoiding $1$ to one element of $\{m,m+1\}$ that it contains; if it contains both, choose either one. Members assigned to the same element contribute at least one additional intersection, so by Proposition~\ref{prop:balance}, their total additional contribution is at least $t(j,2)$. For $j\ge2$, the identity $t(j,2)=t(j-2,2)+j-2$ gives the displayed equality.

For $\ell=2m+1$ and $k\ge m$, take
\[
\F=U(\{1\})\cup\left\{F\in\binom{[n]}k:[2,m]\subseteq F\right\}.
\]
Then $|\F|=\binom{n-1}{k-1}+\binom{n-m}{k-m+1}=M_{2m+1,k}(n)$. If exactly $j$ of $2m+1$ selected members avoid $1$, their cumulative intersection is at least
\[
\binom{2m+1-j}{2}+(m-1)\binom j2=T_{2m+1}+1+\frac m2(j-2)(j-3)\ge T_{2m+1}+1,
\]
since $j$ is an integer. Thus the construction is admissible even at threshold $T_{2m+1}+1$. By monotonicity in $q$, the upper bound already proved also gives $e(n,k,2m+1,T_{2m+1}+1)=M_{2m+1,k}(n)$. This equality at the adjacent threshold is already contained in Theorem~\ref{thm:KW1}, with $s=m$ and $\ell=2m+1$; here $2s+1=\ell$, $k\ge m$, and $T_{2m+1}+1=\binom{2m}{2}-m$. For $m\ge3$ and $k\ge m$, both thresholds also follow from Theorem~\ref{thm:extra} with $r=1$, $d=m-1$, and $a=3$.

Finally, suppose that $\ell=2m+1$ and $k=m-1$. Then $m\ge3$. Let
\[
\F=U(\{1\})\cup\big\{[2,m],\ [2,m-1]\cup\{m+1\}\big\}.
\]
Note that the family $\F$ has $\binom{n-1}{m-2}+2$ members. If both added sets are among $\ell$ selected members, their cumulative intersection is at least $\binom{\ell-2}{2}+m-2=T_\ell$. If at most one is selected, it is at least $\binom{\ell-1}{2}>T_\ell$. This proves the remaining lower bound.
\end{proof}

\noindent\textbf{Remark (the remaining values of $k$).} Fix $\ell\ge4$ and let $m=\lfloor\ell/2\rfloor$. For $k=1$ the maximum is $\ell-1$ for sufficiently large $n$, since $T_\ell>0$ and distinct singletons are disjoint. If $2\le k\le m-2$, then $T_\ell-\binom{\ell-2}{2}=m-2\ge k$. Distinct $k$-sets  intersect  in at most $k-1$ points, so  by  Lemma~\ref{lem:recursive} with $r=1$ and $j=2$ we have $e(n,k,\ell,T_\ell)\le\binom{n-1}{k-1}+1$. A full $1$-star together with one $k$-set avoiding its center attains the bound because at least $\ell-1$ of any $\ell$ members share the center.

\section{Beyond unions of stars with disjoint centers}\label{sec:triangle}
We now show that there exist extremal families whose structure differs from that of the examples above.

In Theorem~\ref{thm:triangle}, we get an infinite family of parameters $\ell,q$ for which the extremal construction has three $2$-centers forming a triangle. For $k\ge3$, consider
\[
\T_{n,k}=\left\{F\in\binom{[n]}k:1\in F\text{ or }|F\cap\{2,3,4\}|\ge2\right\}.
\]
For sufficiently large $n$, its minimal centers are $\{1\},\{2,3\},\{2,4\},\{3,4\}$. In particular, the members avoiding $1$ have no common element. In the proof of uniqueness, the triangle yields exactly $\binom{n-5}{k-3}$ more members than three $2$-centers with a common endpoint.

\begin{theorem}\label{thm:triangle}
Fix integers $k\ge3$ and $m\ge2$. If $14m^2-6m+2\le q\le14m^2-5m$, then
\[
e(n,k,7m,q)=\binom{n-1}{k-1}+3\binom{n-4}{k-2}+\binom{n-4}{k-3}
\]
for sufficiently large $n$. Moreover, equality holds only for families isomorphic to $\T_{n,k}$.
\end{theorem}
\begin{proof}
Denote $\ell=7m$. We first show that $\T_{n,k}$ satisfies the required condition. 
Counting the members avoiding $1$ according to whether they contain two or three elements of $\{2,3,4\}$, we obtain
\[
|\T_{n,k}|=\binom{n-1}{k-1}+3\binom{n-4}{k-2}+\binom{n-4}{k-3}.
\]
Take any $\ell$ distinct members from $\T_{n,k}$, and suppose that exactly $j$ of them avoid $1$. Assign each of these $j$ members to one of the three $2$-centers it contains. Any two assigned centers intersect, and members assigned to the same center have intersection of size at least two. Thus the cumulative intersection is at least $\phi(j)=\binom{\ell-j}{2}+\binom j2+t(j,3)$. The expression $\phi(j)-\phi(j-1)=2j-\ell-1+\lfloor(j-1)/3\rfloor$ is increasing, with values $-2$ at $j=3m$ and $1$ at $j=3m+1$. Hence
\[
\min_{0\le j\le\ell}\phi(j)=\phi(3m)=\binom{4m}{2}+\binom{3m}{2}+3\binom m2=14m^2-5m.
\]
Therefore $\T_{n,k}$ is admissible. Choosing $4m$ sets from the $1$-star and $m$ from each of the three $2$-stars, with all petals pairwise disjoint and disjoint from $\{1,2,3,4\}$, gives $\cum_{7m}(\T_{n,k})=14m^2-5m$.

Now let $\F$ be an extremal family, and let $\K$ be the family of minimal centers supplied by Theorem~\ref{thm:structure}. Thus $\F=\bigcup_{K\in\K}\St(K)$, where $\K$ is an antichain of bounded size. Since $q>0$, we have $\emptyset\notin\K$.

If $\K$ contains no set of size $1$, then $|\F|=O(n^{k-2})$, contradicting $|\F|\ge|\T_{n,k}|=\Theta(n^{k-1})$. On the other hand, Lemma~\ref{lem:reduction} implies that we cannot have two or more such sets, since
\[
q-t(7m,2)\ge14m^2-6m+2-t(7m,2)\ge\frac{7m^2-10m+7}{4}>0\qquad(m\ge2).
\]
The second inequality follows from $t(s,2)=\lfloor(s-1)^2/4\rfloor$ for $s\ge1$.
Hence $\K$ contains exactly one set of size $1$, which we may assume to be $\{1\}$.

Since $\K$ is an antichain, all its other sets avoid $1$ and have size at least $2$. If at most two have size $2$, then
\[
\begin{aligned}
|\F|&\le\binom{n-1}{k-1}+2\binom{n-3}{k-2}+O(n^{k-3})\\
&<|\T_{n,k}|
\end{aligned}
\]
for sufficiently large $n$, a contradiction. 
Hence $\K$ contains three distinct $2$-sets $K_1,K_2,K_3$.

Whenever we choose sets from these stars below, we take their petals pairwise disjoint and disjoint from $\{1\}\cup K_1\cup K_2\cup K_3$ and from any additionally specified set. This is possible for sufficiently large $n$ since $k\ge3$.

We claim that every set in $\F$ contains $1$ or one of $K_1,K_2,K_3$. Suppose otherwise, and choose $B\in\F$ containing neither $1$ nor any $K_i$. Then $|B\cap K_i|\le1$ for every $i$. Choose $4m$ sets from $\St(\{1\})$ and respectively $m,m,m-1$ sets from $\St(K_1),\St(K_2),\St(K_3)$, with all petals avoiding $B$. Together with $B$, these are $7m$ distinct sets in $\F$.

Each of the $4m$ sets chosen from $\St(\{1\})$ is disjoint from each of the remaining $3m$ sets. Among these $3m$ sets, each pair intersects in at most one element unless both sets were chosen from the same $\St(K_i)$, in which case their intersection has size two. Their total cumulative intersection is therefore at most
\[
\binom{4m}{2}+\binom{3m}{2}+2\binom m2+\binom{m-1}{2}=14m^2-6m+1<q,
\]
a contradiction. It follows that
\[
\F=U(\{1\})\cup\St(K_1)\cup\St(K_2)\cup\St(K_3).
\]

The sets $K_1,K_2,K_3$ must be pairwise intersecting. Indeed, if $K_1\cap K_2=\emptyset$, choose $3m$ sets from $\St(\{1\})$ and $2m$ sets from each of $\St(K_1)$ and $\St(K_2)$. Their cumulative intersection is
\[
\binom{3m}{2}+4\binom{2m}{2}=\frac{25m^2-11m}{2}<14m^2-6m+2\le q,
\]
again a contradiction.

Three distinct pairwise intersecting sets of size $2$ either form a triangle or have a common element. In the first case, $\F$ is isomorphic to $\T_{n,k}$. In the second case, write $K_1=\{a,b\}$, $K_2=\{a,c\}$, and $K_3=\{a,d\}$. Then
\[
|\F|=\binom{n-1}{k-1}+\binom{n-2}{k-1}-\binom{n-5}{k-1}=|\T_{n,k}|-\binom{n-5}{k-3}<|\T_{n,k}|,
\]
where the second equality follows by applying Pascal's identity to the binomial coefficients in $|\T_{n,k}|$, contradicting extremality. Thus every extremal family is isomorphic to $\T_{n,k}$.
\end{proof}


\begin{thebibliography}{99}
\bibitem{AK} R. Ahlswede and L. H. Khachatrian, The complete intersection theorem for systems of finite sets, \emph{European J. Combin.} \textbf{18} (1997), 125--136.

\bibitem{ALWZ} R. Alweiss, S. Lovett, K. Wu, and J. Zhang, Improved bounds for the sunflower lemma, \emph{Ann. of Math.} \textbf{(2) 194} (2021), 795--815.

\bibitem{BCW} T. Bell, S. Chueluecha, and L. Warnke, Note on sunflowers, \emph{Discrete Math.} \textbf{344} (2021), no. 7, 112367.

\bibitem{CLZ} M. Cao, H. Liu, and H. Zhang, A near-optimal linear range for the Erd\H{o}s Matching Conjecture, arXiv:2608.19118 (2026).

\bibitem{CSW} C. Chi, S. Sun, and Y. Wang, A proof of the Erd\H{o}s Matching Conjecture for large matchings via sharp tail probability for sums of i.i.d. nonnegative random variables, arXiv:2610.16203 (2026).

\bibitem{EMC} P. Erd\H{o}s, A problem on independent $r$-tuples, \emph{Ann. Univ. Sci. Budapest. E\H{o}tv\H{o}s Sect. Math.} \textbf{8} (1965), 93--95.

\bibitem{Erdos} P. Erd\H{o}s, On the combinatorial problems which I would most like to see solved, \emph{Combinatorica} \textbf{1} (1981), 25--42.

\bibitem{EKR} P. Erd\H{o}s, C. Ko, and R. Rado, Intersection theorems for systems of finite sets, \emph{Quart. J. Math. Oxford Ser.} \textbf{(2) 12} (1961), 313--320.

\bibitem{ER} P. Erd\H{o}s and R. Rado, Intersection theorems for systems of sets, \emph{J. London Math. Soc.} \textbf{35} (1960), 85--90.

\bibitem{FKN} P. Frankl, G. O. H. Katona, and K. Nagy, Sharpening of the Erd\H{o}s--Ko--Rado theorem, \emph{Period. Math. Hungar.} \textbf{93} (2026), 1--5.

\bibitem{KW} G. O. H. Katona and J. Wang, Nearly Erd\H{o}s--Ko--Rado theorems, arXiv:2601.06871v1 (2026).

\bibitem{Moura} L. Moura, Maximal $s$-wise $t$-intersecting families of sets: kernels, generating sets, and enumeration, \emph{J. Combin. Theory Ser. A} \textbf{87} (1999), 52--73.

\bibitem{Nagy} K. Nagy, A new intersection condition in extremal set theory, arXiv:2504.14389v2 (2025).

\bibitem{OpenAI} OpenAI, An exponential bound for sunflowers, preprint, November 24, 2026, \url{https://github.com/openai/math/blob/main/preprints/An-exponential-bound-for-sunflowers-November-24-2026/paper.pdf}.

\bibitem{Rao} A. Rao, Coding for sunflowers, \emph{Discrete Anal.} (2020), Paper No. 2, 8 pp.
\end{thebibliography}
\end{document}